\documentclass[12pt, reqno]{amsart}
\usepackage[T2A]{fontenc}
\usepackage[utf8]{inputenc}
\usepackage{amsmath,amsopn,amssymb,amsthm,amsfonts}
\usepackage[russian, english]{babel}
\usepackage[backref=page, breaklinks=true,colorlinks=true,linkcolor=blue,citecolor=blue,urlcolor=blue]{hyperref}

\usepackage{graphicx}
\usepackage{color}

\definecolor{dkgreen}{rgb}{0,.4, 0}
\definecolor{dkblue}{rgb}{0,0,.55}

\renewenvironment{proof}[1][Proof]{\textbf{#1.} }{\ \rule{0.5em}{0.5em}}

\def\WN{W_N}
\def\WD{W_D}

\def\Fuv{F_{uv}}
\def\Fb{F_{b}}
\def\Fc{F_{c}}

\newtheorem{theorem}{Theorem}
\newtheorem{prop}{Proposition}
\newtheorem{lemma}{Lemma}
\newtheorem{corollary}{Corollary}

\newtheorem{conjecture}{Conjecture}

\theoremstyle{definition}

\begin{document}

\title
[The Popoviciu problem for pentagons]
{The Popoviciu problem for pentagons}
\author{Richard~D.~Mabry, Yuri\u{\i}~G.~Nikonorov}

\address{Richard D. Mabry \newline
Louisiana State University in Shreveport,\newline
Shreveport, LA 71115, USA}
\email{richard.mabry@lsus.edu}

\address{Yuri\u{\i} G. Nikonorov \newline
Southern Mathematical Institute of the Vladikavkaz \newline
Scientific Center of the Russian Academy of Sciences, \newline
Vladikavkaz, Vatutina st., 53, 362025, Russia}
\email{nikonorov2006@mail.ru}

\begin{abstract}
We study Popoviciu's problem and its generalization for convex pentagons in the Euclidean plane. Given a convex pentagon $ABCDE$, points $A_1$, $B_1$, $C_1$, $D_1$, $E_1$ are chosen on its sides $AB,BC,CD,DE,EA$ with the same ratio $k>0$. The lines $AB_1,BC_1,CD_1,DE_1,EA_1$ form an inner pentagon $FGHIJ$. Let $S$ and $s$ be the areas of $ABCDE$ and $FGHIJ$, respectively. We prove the sharp lower bound
$s/S\ge \frac{1}{(k+1)(k^2+k+1)}$,
with equality if and only if three consecutive vertices of $ABCDE$ coincide. For $k=1$ we obtain the exact upper bound
$
s/S\le \mathcal{M}(1),
$
where
$$
\mathcal{M}(1)=\frac{1}{3}\sqrt{70}\cos\left(\frac{1}{3}\arccos\left(-\frac{4537}{560\sqrt{70}}\right)\right)-\frac{13}{12}
=0.5090293\ldots,
$$
and describe all equality cases. We also formulate a conjecture giving the exact value of the upper bound $\mathcal{M}(k)$ for all $k>0$, together with supporting evidence.

\vspace{2mm}


\vspace{2mm} \noindent Key words and phrases:  area, Euclidean plane, extremal problems, polygons.
\end{abstract}

\maketitle

\section{Introduction and the main results}

Let us recall a problem posed in {\it Gazeta Matematic\u{a}} in 1943
by the outstanding Romanian mathematician Tiberiu Popoviciu, see \cite{Pop1943} (for more details, see the final part of~\cite{Mabry}).

Let $ABCD$ be a convex quadrilateral in the Euclidean plane.
Let us consider the points
$A_1$, $B_1$, $C_1$, and $D_1$ of the segments
 $AB$, $BC$, $CD$, and $DA$ respectively, such that
$$
\frac{|A A_1|}{|A_1B|}=
\frac{|B B_1|}{|B_1C|}=
\frac{|C C_1|}{|C_1D|}=
\frac{|D D_1|}{|D_1A|}=1.
$$
The straight lines
$AB_1$, $BC_1$, $CD_1$, $DA_1$ form a quadrilateral $KLMN$
situated inside $ABCD$.
Let us denote by $S$ and $s$ the areas of the quadrilaterals
$ABCD$ and $KLMN$ respectively. The problem
consists in proving the inequality
$$
\frac{1}{6}\,S \leq s \leq \frac{1}{5}\,S
$$
and in the study of cases of equality.

Naturally, the question arises as to where the quantities $1/6$ and $1/5$ come from in the formulation of the above problem.
And they appeared thanks to special examples.
We have $S=5s$ in the case when
$ABCD$
is a parallelogram (a rectangle or a square in particular).
The equality $S=6s$ we obtain if two adjacent vertices of $ABCD$
coincide. In particular, if $C=B$, then $B_1=L=M=C=B$ and $K=A_1$.

The solution of this problem was obtained by
Yu.G.~Nikonorov in \cite{Nikk}, whereas  Yu.G.~Nikonorov and Yu.V.~Nikonorova solved  some natural generalization of the Popoviciu's problem in \cite{NikNik2000}.
Later the same results were obtained by R.~Mabry in~\cite{Mabry} and by J.M.~Ash, M.A.~Ash, and P.F.~Ash
in \cite{AAA2009}.
\medskip

\begin{figure}[t]
\center{\includegraphics[width=0.89\textwidth]{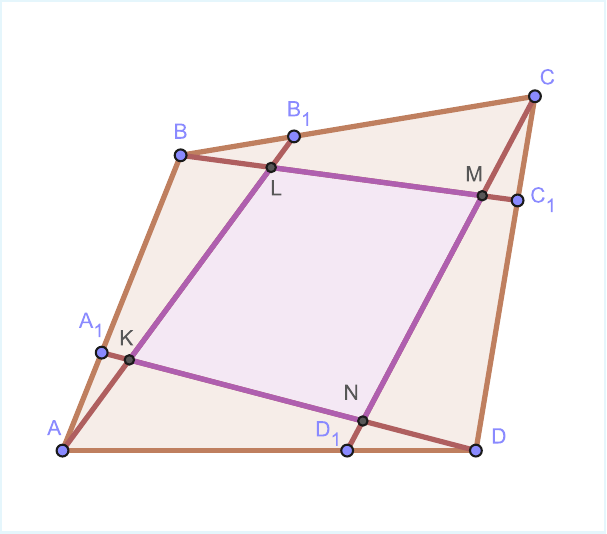}}
\caption{The generalization of Popoviciu's problem for quadrilaterals.}
\label{PopovPr_main}
\end{figure}

Now, let us consider {\it the generalization of Popoviciu's problem.}
Let $ABCD$ be any convex quadrilateral in the Euclidean plane.
Let us consider the points
$A_1$, $B_1$, $C_1$, and $D_1$ of the segments
 $AB$, $BC$, $CD$, and $DA$ respectively, such that
$$
\frac{|A A_1|}{|A_1B|}=
\frac{|B B_1|}{|B_1C|}=
\frac{|C C_1|}{|C_1D|}=
\frac{|D D_1|}{|D_1A|}=k
$$
for some fixed $k>0$.
The straight lines
$AB_1$, $BC_1$, $CD_1$, $DA_1$ form a quadrilateral $KLMN$
($K$, $L$, $M$, $N$ are the intersection points for the first and the fourth,
the first and the second, the second and the third, the third and the fourth straight lines respectively),
situated inside $ABCD$; see Fig.~\ref{PopovPr_main}.

\medskip

\begin{figure}[t]
\center{\includegraphics[width=0.95\textwidth]{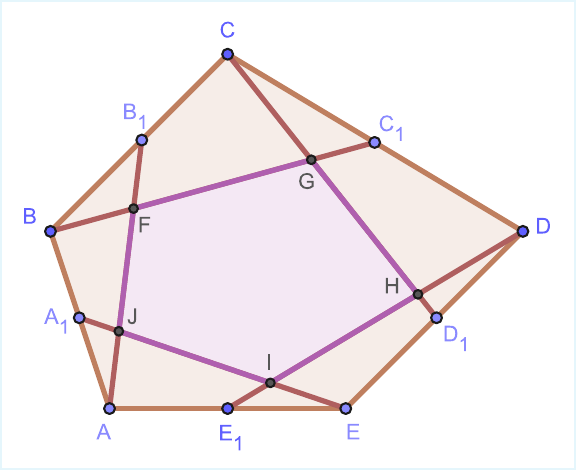}}
\caption{Popoviciu's problem for pentagons.}
\label{PopovPent}
\end{figure}

Let us denote by $S$ and $s$ the areas of the quadrilaterals
$ABCD$ and $KLMN$ respectively.
The generalization of Popoviciu's problem consists in finding exact upper and lower bounds for the ratio $s/S$ for any given $k>0$.

\begin{theorem}[\cite{NikNik2000}]\label{cr2.1.thm.1}
For an arbitrary convex quadrilateral in the Euclidean plane and for any $k>0$,
the inequality
$$
\frac{1}{(k+1)(k^2+k+1)}\,\cdot S \leq s \leq \frac{1}{2k^2+2k+1}\,\cdot S\,
$$
holds.
Moreover, if $S>0$ then the equality $(k+1)(k^2+k+1)\,s=S$ is fulfilled exactly for
degenerate
quadrilaterals with two coinciding vertices, whereas the set of quadrilaterals with the property $(2k^2+2k+1)\,s=S$
contains all parallelograms, but not only them.
\end{theorem}

To our knowledge, the simplest proof of this result is published in \cite{Nik2025}, other versions of the proof can be found in \cite{AAA2009} and \cite{Mabry}.
\bigskip

The story of the corresponding analogue of the Popoviciu problem
for pentagons
begins in the papers \cite{Dudkin} and \cite{Kiz}.

Let $ABCDE$ be any convex pentagon in the Euclidean plane.
Let us consider the points
$A_1$, $B_1$, $C_1$, $D_1$, and $E_1$ of the segments
$AB$, $BC$, $CD$, $DE$, and $EA$, respectively, such that
$$
\frac{|A A_1|}{|A_1B|}=
\frac{|B B_1|}{|B_1C|}=
\frac{|C C_1|}{|C_1D|}=
\frac{|D D_1|}{|D_1E|}=
\frac{|E E_1|}{|E_1A|}
=1.
$$
The straight lines
$AB_1$, $BC_1$, $CD_1$, $DE_1$, $EA_1$ form a pentagon $FGHIJ$
situated inside $ABCDE$.
Let $S$ and $s$ denote the areas of the
pentagons
$ABCDE$ and $FGHIJ$, respectively.
The problem is to find the best possible constants $C_1$ and $C_2$ such that
$$
C_1\,\cdot  S \leq s \leq C_2 \, \cdot S
$$
and examine all cases of equalities, see Fig.~\ref{PopovPent}.

\begin{theorem}[Dudkin~--~Kizbikenov, \cite{Dudkin, Kiz}]\label{cr2.1.thm.2}
For an arbitrary convex pentagon in the Euclidean plane,
the inequality
$$
\frac{1}{6}\,\cdot S \leq s < \frac{51}{100}\,\cdot S\,
$$
holds. Moreover, if $S>0$ then the equality $6\,s=S$ is fulfilled exactly for
pentagons with three  consecutive coinciding vertices.
\end{theorem}

Hence, we see that $C_1=1/6$.
The inequality $\frac{1}{6}\,\cdot S \leq s$ was proved by F.~Dudkin,
while he obtained a weaker result for the upper bound: $s < \frac{13}{25}\,\cdot S$.
The inequality $s < \frac{51}{100}\,\cdot S$ was obtained by K.~Kizbikenov.
To our knowledge, prior to the present paper,
the exact value of the constant $C_2$ has not yet been published anywhere, though it has been known  \cite{Dudkin} that there exist pentagons such that $s> \frac{127}{250} \cdot S$.

\medskip
Now let us consider {\it the generalization of Popoviciu's problem for pentagons}.
Let $ABCDE$ be a convex pentagon in the Euclidean plane.
Consider the points
$A_1$, $B_1$, $C_1$, $D_1$, and $E_1$ of the segments
$AB$, $BC$, $CD$, $DE$, and $EA$, respectively, such that
$$
\frac{|A A_1|}{|A_1B|}=
\frac{|B B_1|}{|B_1C|}=
\frac{|C C_1|}{|C_1D|}=
\frac{|D D_1|}{|D_1E|}=
\frac{|E E_1|}{|E_1A|}
=k>0.
$$
The straight lines
$AB_1$, $BC_1$, $CD_1$, $DE_1$, $EA_1$ form a pentagon $FGHIJ$
located inside $ABCDE$.
Let  $S=S(k)$ and $s=s(k)$ denote the areas of the
pentagons
$ABCDE$ and $FGHIJ$, respectively. The problem
is as follows: find the best possible constants $C_1=C_1(k)$ and $C_2=C_2(k)$ such that
$$
C_1\,\cdot  S \leq s \leq C_2 \, \cdot S
$$
and study all cases of equalities.
\medskip

We present a solution to Popoviciu's problem for pentagons, giving the exact value of $C_2(1)$. We prove the corresponding inequality for the lower bound $C_1(k)$
of the generalized Popoviciu's problem for pentagons.
We also propose exact values for $C_2(k)$.
Our main results are the following two theorems.

\medskip

\begin{theorem}\label{th.min_pent_k}
For every $k>0$ and every convex pentagon $ABCDE$, we have the inequality
$s\cdot (k+1)(k^2+k+1)\geq S$.
If $S\neq 0$, then the equality  $s\cdot (k+1)(k^2+k+1)= S$ holds if and only if  $ABCDE$ has three consecutive coinciding vertices.
In particular, we have  $C_1(k)= \frac{1}{(k+1)(k^2+k+1)}$.
\end{theorem}

\begin{theorem}\label{th.max_pent_1}
If $k=1$, then we have the inequality $s\leq \mathcal{M}(1)\cdot S$ for any
convex pentagon $ABCDE$,
where
$$
\mathcal{M}(1)=\frac{1}{3} \sqrt{70} \cos \left(\frac{1}{3} \arccos \left(-\frac{4537}{560 \sqrt{70}}\right)\right)-\frac{13}{12}=
0.5090293...\,.$$
If $S\neq 0$, then the equality  $s= \mathcal{M}(1)\cdot S$ holds if and only if {\rm(}up to a cyclic permutation of the labels of ABCDE{\rm)}
the triangle $EBC$ is nondegenerate, the points $A$ and $D$ are on its sides $EB$ and $EC$, respectively, such that $|EA|/|AB|=u_{\star}$ and $|ED|/|DC|= v_{\star}$, where
\begin{eqnarray*}
v_{\star}& = &\frac{2}{3} \sqrt{10} \cos \left(\frac{1}{3} \arccos \left(\frac{251}{80 \sqrt{10}}\right)\right)+\frac{1}{3}=2.439680923...\,,\\
u_{\star}& = &4 \cdot v_{\star}+ 3 = 12.75872370...\,.
\end{eqnarray*}
In particular, we have $C_2(1)= \mathcal{M}(1)$.
\end{theorem}

\section{Some ideas and methods}

We will call a convex $n$-gon {\it nondegenerate} if all its vertices are distinct and all angles are strictly between $0$ and $\pi$.

Let $A_0A_1A_2A_3A_4$
be a  convex (possibly, degenerate) pentagon in the Euclidean plane whose vertex indices are taken from $\mathbb{Z}_5$.
We will call it {\it favorable} if it has a non-zero area and there is $i\in \mathbb{Z}_5$ such that
the rays $A_iA_{i+1}$ and  $A_iA_{i-1}$ intersect the line $A_{i+2}A_{i+3}$.

The property of being favorable (for convex pentagons) is affine. On the other hand, we have the following obvious result.

\begin{lemma}\label{le1.1}
Let $A_0A_1A_2A_3A_4$
be a convex pentagon in the Euclidean plane with non-zero area. Then
the rays $A_iA_{i+1}$ and  $A_iA_{i-1}$ intersect the line $A_{i+2}A_{i+3}$
if and only if $\angle A_i+\angle A_{i+1}>\pi$ and  $\angle A_{i+2}+\angle A_{i+3}>\pi$.
\end{lemma}

\begin{lemma}\label{le1.2}
Let $ABCDE$
be a nondegenerate convex pentagon in the Euclidean plane. Then there is a cyclic permutation of the labels $A,B,C,D,E$ such that
$\angle A+\angle B>\pi$ and  $\angle C+\angle D>\pi$.
\end{lemma}

This lemma implies the following obvious corollary.
\begin{corollary}\label{cor_le1}
Any nondegenerate convex pentagon in the Euclidean plane  is favorable.
\end{corollary}

\subsection{The main parametrization for favorable pentagons}
Following   \cite{Dudkin} and \cite{Kiz}, we
now invoke
a helpful parametrization of the set of favorable pentagons.
\smallskip

\begin{figure}[t]
\begin{center}
\includegraphics[width=0.9\textwidth]{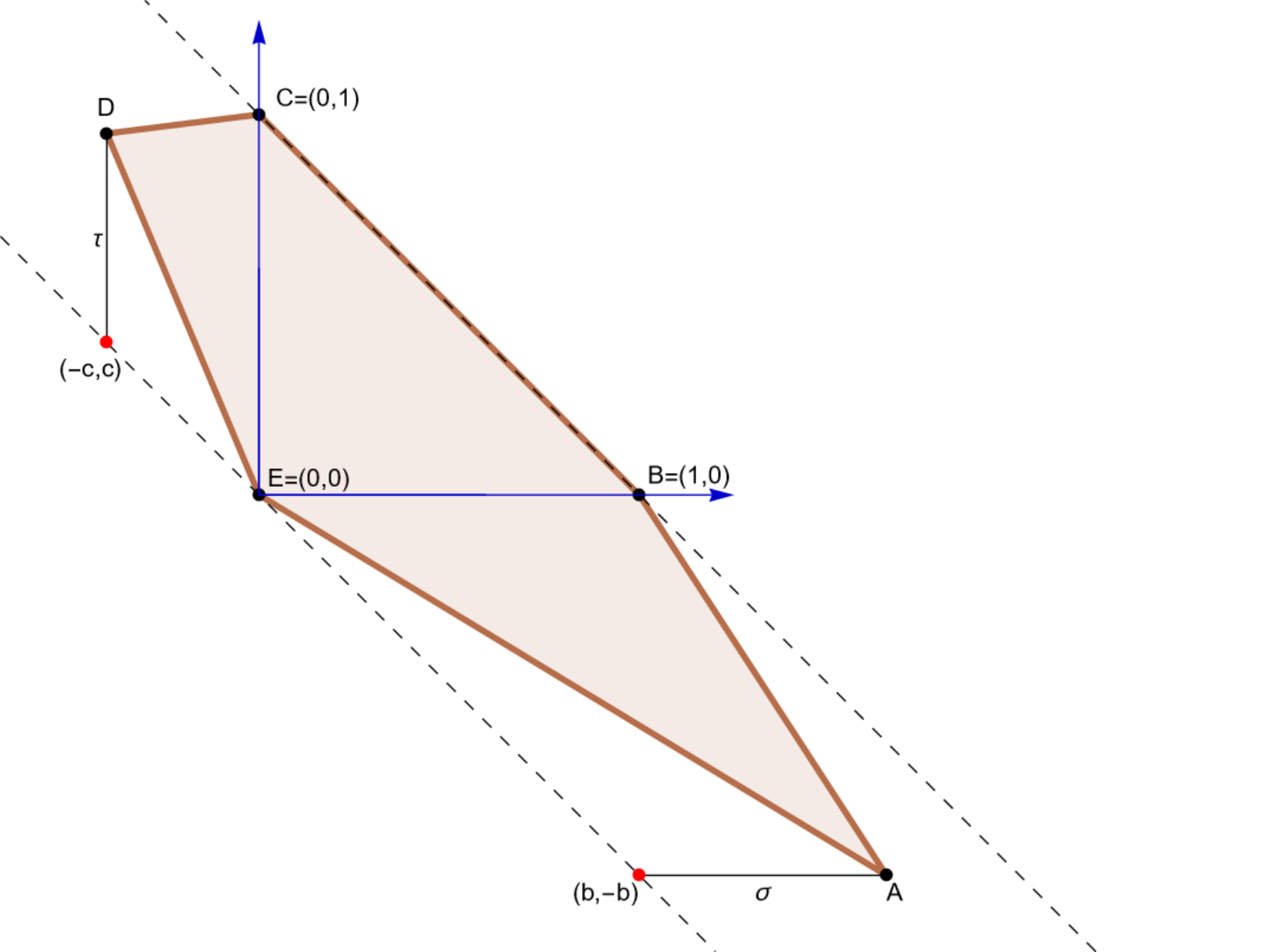}
\end{center}
\caption{The main parametrization for nondegenerate pentagons. The dashed lines are $x+y=0$ and $x+y=1$. The points $A=(a,-b)$ and $D=(-c,d)$ are kept within these lines by having the lengths $\sigma$ and $\tau$ lie in $[0,1]$. We then let $\sigma=u/(1+u)$ and $\tau=v/(1+v)$. A degenerate convex pentagon results if: (i) $\sigma=1$ (so $u\to\infty$)
or $\tau=1$ ($v\to\infty$); (ii) $\sigma=\tau=0$ (so $u=v=0$); or (iii) $b=0$ or $c=0$.}
\label{NewCoord1}
\end{figure}

Let $ABCDE$ be a favorable convex
pentagon. Without loss of generality we may assume that the rays $EA$ and $ED$ intersect the straight line $BC$, so that we can safely use the following coordinate system as follows.
We attach an affine coordinate system to $ABCDE$ so that $E=(0,0)$, $B=(1,0)$, and $C=(0,1)$. Then the vertices $D$ and $A$ lie in the second and fourth quadrants, respectively; see Fig.~\ref{NewCoord1}. Therefore, setting $A=(a,-b)$ and $D=(-c,d)$,
and using that $ABCDE$ is convex and nondegenerate,
we obtain:
\begin{equation}\label{eq_par_pent1}
a>0, \quad b>0, \quad c>0, \quad d>0, \quad ad-bc>0, \quad a - b < 1, \quad  d - c < 1.
\end{equation}

The rays $EA$ and $ED$ intersect the straight line $BC$, which guarantees that vertices $A$ and $D$ lie in the strip between parallel lines $x+y=1$ and $x+y=0$. Consequently, the following inequalities hold:
\begin{equation}\label{eq_par_pent2}
b>0, \quad c>0, \quad 0 < a - b < 1,\quad 0 < d - c < 1.
\end{equation}
It is easy to verify that these conditions imply \eqref{eq_par_pent1}, hence, are sufficient (but not necessary) for the convexity of pentagon $ABCDE$.
\medskip

Since the area of $ABCDE$ is the sum of areas of the triangles $EBC$, $ECD$, and $EAB$, we easily get that
\begin{equation}\label{eq.ar.S1}
2S=1+b+c.
\end{equation}
The area of the pentagon $FGHIJ$ can also be computed using standard formulas.
We get
\begin{equation}\label{eq.ar.s1}
2s= \frac{N_1 + N_2}{D_1 D_2} + \frac{N_3 + N_4}{D_3 D_4} + \frac{N_5 + N_6}{D_4 D_5} + \frac{N_7 + N_8}{D_5 D_2},
\end{equation}
where
\begin{eqnarray*}
D_1 &=& (b + d)k^2 + (a d - b c + d)k + a d - b c,\\
D_2 &=& (a + c)k^2 - (a d - b c - a - 2c)k + c,\\
D_3 &=& (b + 1)k^2 + (a + b)k + b,\\
D_4 &=& (a d - b c - b - c - 1)k^2 + (a d - b c + a - 2b - d - 1)k + a - b - 1,\\
D_5 &=& (c + 1)k^2 + (c - d + 2)k + c - d + 1,\\[4pt]
N_1 &=& (a d - b c)\bigl((-a d + b c)k^2 + d(a d - b c - a - c)k - c d\bigr)(a + k)k,\\
N_2 &=& b c (a d - b c)\bigl((-a d + b c + a + c)k + c\bigr)k,\\
N_3 &=& (a - b - 1)(a + k)(a k + b)(d k + 1)k,\\
N_4 &=& b (a k + b)\bigl(a(d - c - 1)k^2 + (a d - b c - b - d)k + a - b - 1\bigr),\\
N_5 &=& \bigl(a(d - c - 1)k^2 + (a d - b c - b - d)k + a - b - 1\bigr)(d k + 1)(c - d + k + 1),\\
N_6 &=& (a - b - 1) c (c - d + 1) (d k + 1) k^2,\\
N_7 &=& c (d - c - 1)\bigl((a d - b c)k^2 - d(a d - b c - a - c)k + c d\bigr)k,\\
N_8 &=& c (d k + 1)(c - d + k + 1)\bigl((-a d + b c + a + c)k + c\bigr).
\end{eqnarray*}

It is obvious that the value of $s/S$ does not change under affine transformations of the plane.
On the other hand, in this problem we can point out more interesting symmetries.

\subsection{Hidden symmetries}
If we change the vertices of our pentagon by the cycle
$$
A\mapsto B \mapsto C \mapsto D \mapsto E \mapsto A,
$$
and consider a suitable coordinate system, then we get that the value $s/S$ is invariant under the following substitutions
$$
\Bigl( a,b,c,d \Bigr) \mapsto
\left(
\frac{d}{b+d+bc-ad}, \frac{a d - b c}{b+d+bc-ad}, \frac{c - d + 1}{b+d+bc-ad}, \frac{a+c+bc-ad}{b+d+bc-ad}
\right)
$$

It is easy to check that conditions \eqref{eq_par_pent1} (that describe general properties of a nondegenerate convex pentagon) are invariant under all substitutions of this type. On the other hand, conditions \eqref{eq_par_pent2} are not invariant under substitutions of the above type.

\subsection{A new parametrization}

It is easy to see that the value $s/S$ is a rational function, depending on $a,b,c,d,k$.
In what follows, we assume that conditions \eqref{eq_par_pent2} hold (recall that it is true for some
fixing of vertices $E$, $B$, $C$).

Now, we consider the following substitution, following the ideas of the paper~\cite{Kiz}:
\begin{equation}\label{eq.subs_uv}
a = b + \frac{u}{1+u},\qquad d = c + \frac{v}{1+v},
\end{equation}
where $u,v >0$.
Since we assume that
$b>0$, $c>0$,  $0 < a - b < 1$, $0 < d - c < 1$, for any such ordered quadruple of numbers $(a,b,c,d)$
we can find $u,v >0$ such that $a = b + u/(u + 1)$, $d = c + v/(v + 1)$. Therefore, all nondegenerate convex pentagons can be parameterized by the four
parameters $b,c,u,v$, which assume \textit{all positive values}.

Let $W=\WN/\WD$ be the rational function equal to $s/S$, where $\WN=\WN(b,c,u,v)$ and $\WD=\WD(b,c,u,v)$ are polynomials with no common factors.
Note, for example, that
\begin{equation}\label{eq.Wb0c0}
W_1(u,v,k):=W(b=0,c=0,u,v,k)=\frac{N(u,v,k)}{D(u,v,k)}\,,
\end{equation}
where
\begin{eqnarray*}
N(u,v,k)&=& u v k^3 + \bigl(u^2 v+u v^2 + u^2 + 3uv + v^2 + 2u\bigr) k^2 \\
&& + \bigl(2u v^2 + 3uv + 2v^2 + u + 2v\bigr) k + \bigl(u v^2 + 2uv + v^2 + u + 2v + 1\bigr),\\
D(u,v,k)&=& (u+1)(v+1) \bigl( (u+v+1) k^3 + (u+3v+2) k^2 + (3v+2) k + (v+1) \bigr).
\end{eqnarray*}

Note that $\WD >0$ for all  $k>0$ and all convex nondegenerate pentagons. Indeed, simple computations imply that  $\WD$ has no negative coefficients:
$$
\begin{aligned}
&\WD = (b + c + 1)(u+1)(v+1)\bigl(c k^2 v + c k^2 + k^2 v + k^2 + k v + 2k + 1\bigr)\\
&\times \bigl(b k^2 u + b k^2 + 2b k u + k^2 u + 2b k + b u + k^2 + k u + b\bigr)\\
&\times \bigl(b k^2 u + c k^2 v + b k^2 + b k u + c k^2 + c k v + k^2 u + k^2 v + b k + c k + k^2 + 2k v + k + v + 1\bigr)\\
&\times \bigl(b k^2 u v + c k^2 u v + b k^2 u + b k^2 v + c k^2 u + c k^2 v + c k u v + k^2 u v + b k^2 + b k u + c k^2 + c k u\bigr. \\
&\bigl.\quad + 2c k v + c u v + k^2 u + b k + 2c k + c u + c v + k u + c\bigr)\\
&\times \bigl(b k^2 u v + c k^2 u v + b k^2 u + b k^2 v + b k u v + c k^2 u + c k^2 v + 2c k u v + k^2 u v + b k^2 + b k v \bigr.\\
&\bigl. \quad + b u v + c k^2 + 2c k u + c k v + c u v + k^2 v + 2k u v + b v + c k + c u + k v + u v\bigr).
\end{aligned}
$$
\medskip

\subsection{On non-favorable pentagons}

Now we consider the case of non-favorable pentagons.
This is important for a complete description of the cases of equality in the theorems we prove.

If a pentagon $ABCDE$ is not favorable but has non-zero area, then (by Lemma~\ref{le1.2}), up to affine transformation,
its vertices are as follows:
$E=(0,0)$, $A=(b,-b)$, $B=(1,0)$, $C=(0,1)$, and $D=(-c,c)$, where $b, c \geq 0$.

Therefore, we can parameterize all these pentagons by pairs $(b,c)$, that can be obtained from $(b,c,u,v)$, where $u=v=0$.

Therefore, the case of non-favorable pentagons is a limiting case of favorable pentagons for $u=v=0$.
Consequently, we will obtain all necessary results on non-favorable pentagons, substituting $u=v=0$ in all formulas for
favorable pentagons.

\begin{figure}[t]
\center{\includegraphics[width=0.7\textwidth]{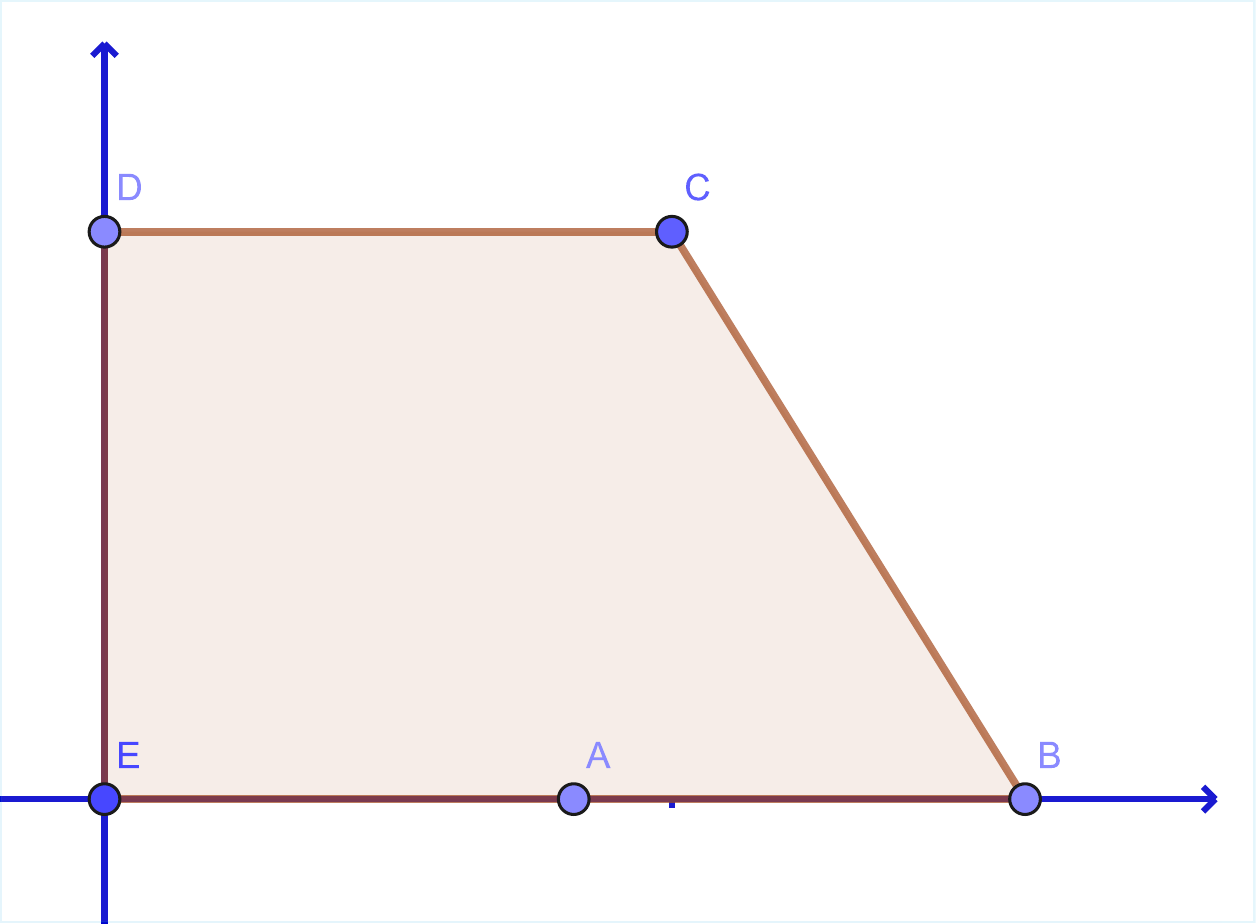}}
\caption{Non-favorable degenerate pentagon.}
\label{PopovPr_coord}
\end{figure}

\section{The proofs of the main results}

This section is devoted to the proofs of
Theorem  \ref{th.min_pent_k} and \ref{th.max_pent_1}.

\subsection{The lower bound result for $s/S$}

The above parametrization leads us to a proof of the lower bound result for $s/S$.
\medskip

\begin{proof}[Proof of Theorem \ref{th.min_pent_k}]
Let us prove that
$$
\frac{s}{S}= \frac{\WN}{\WD} \geq \frac{1}{(k+1)(k^2+k+1)}
$$
for all non-negative $b,c,u,v,k$.

It should be noted that the polynomial $(k+1)(k^2+k+1)\WN - \WD$ is divisible by~$k$.
Now, we consider the polynomial $L_1 = k^{11} \cdot \Bigl(b^5 + c^5\Bigr) + k^4\cdot u\cdot v \Bigl( u+v \Bigr)$ and the polynomial
$$
L_2=\frac{(k+1)(k^2+k+1)\cdot \WN - \WD}{k}-L_1.
$$
It is easy to check that the degrees of $L_2$ with respect to $b,c,u,v,k$ are $5,5,5,5,12$ respectively.
Such a polynomial could have up to $16848=6^4\cdot 13$ terms.
In this case, $L_2$ has exactly $8397$ terms. But most importantly, none of those terms have a negative coefficient!
This is easy to check using any computer algebra system.

Hence, we obtain that
$$
(k+1)(k^2+k+1)\, \WN - \WD\geq k\, L_1= k^{12}  \Bigl(b^5 + c^5\Bigr) + k^5 u v  \Bigl( u+v \Bigr).
$$
Therefore, for any (even degenerate) pentagons we have $(k+1)(k^2+k+1)\, \WN - \WD\geq 0$. Moreover, if at least one of the numbers $b, c, u v$ is not zero, then $L_1>0$ and $(k+1)(k^2+k+1)\, \WN - \WD> 0$.

It should be noted also that $\WN$ and $\WD$ are divisible by $uv$ when $b=c=0$. Hence, if $b=c=0$, then
$$
\frac{(k+1)(k^2+k+1)\, \WN - \WD}{k^5uv}\geq u+v.
$$
Therefore, the equality
$$
\frac{s}{S}= \frac{\WN}{\WD} = \frac{1}{(k+1)(k^2+k+1)}
$$ in our construction is possible if and only if $b=c=u=v=0$, which means $E=A=D$. The theorem is proved for all favorable pentagons with the considered parametrization (in particular, for all nondegenerate pentagons). For $u=v=0$ we also get the case of non-favorable pentagons.
\end{proof}

\subsection{On the upper bound result for $s/S$}

After numerous experiments and analysis of some special cases, we can put forward the hypothesis
that the maximal value of $s/S=W$ for any given positive $k$ is achieved at the maximum point of the function \eqref{eq.Wb0c0}
of non-negative variables $u$ and~$v$. Recall that $W_1(u,v,k)=W(b=0,c=0,u,v,k)$. It is easy to check that
\begin{eqnarray*}
W_1(u=0,v,k)&=&\frac{(k v + v + 1)^2}{(v + 1)(k + 1)(k^2 v + k^2 + 2k v + k + v + 1)}, \\
W_1(u,v=0,k)&=&\frac{k^2 u^2 + 2k^2 u + k u + u + 1}{(u + 1)(k + 1)(k^2 u + k^2 + k + 1)}
\end{eqnarray*}
for non-negative $u$ and $v$. We have
$W_1(u=0,v=0,k)=\frac{1}{(k + 1)(k^2 + k + 1)}$, both the functions $v \mapsto W_1(u=0,v,k)$ and $u \mapsto W_1(u,v=0,k)$ increase in positive direction up to the value $1/(k+1)$ at infinity.

In order to find the critical points, we should solve the following system for the numerators of $\frac{\partial W_1}{\partial u}$ and $\frac{\partial W_1}{\partial v}$:

\[
\begin{aligned}
& k \bigl(k^4 u^2 v - k^4 v^2 - k^4 v - 4k^3 u v - 4k^3 v^2 - 2k^3 u - 6k^3 v - 2k^2 u v - 6k^2 v^2\bigr.\\
& \bigl. - 2k^3 - 2k^2 u - 8k^2 v - 4k v^2 - 3k^2 - 6k v - v^2 - 2k - 2v - 1 \bigr)=0,\\
& k \bigl(-k^4 u v^2 + k^4 u^2 - 2k^3 u v^2 + k^4 u + 2k^3 v^2 - k^2 u v^2 + 2k^3 v \bigr.\\
&\bigl. + 5k^2 v^2 + k^2 u + 6k^2 v + 4k v^2 + 2k^2 + 6k v + v^2 + 2k + 2v + 1 \bigr)=0.
\end{aligned}
\]

By the elimination of $u$ and $v$ and taking into account that $k, u, v >0$, we get the point $(u_{\star},v_{\star})$, where
$$
u_{\star} = \frac{(k + 1)^2}{k^2} \cdot v_{\star}+ \frac{2k + 1}{k^2}, \quad v_{\star} = \frac{\mathcal{R}}{6(k+1)^2} + \frac{8(k+4)(k+1)}{3 \mathcal{R}} + \frac{1}{3},
$$
$$
\mathcal{R}=\sqrt[3]{ \left(12k\sqrt{-3(5k+32)k} + 44k^2 + 448k + 512\right) (k+1)^4}.
$$

Note that $v_{\star}$ is the largest root of the cubic polynomial
$$
(k+1)^2 v^3 - (k+1)^2 v^2 - (k+1)(k+5)v - (2k+3),
$$
that can be also written in trigonometric form as
$$
v_{\star} = \frac{1}{3}\left(1 + 4\sqrt{\frac{k+4}{k+1}} \cos\left(\frac{1}{3}\arccos\left(\frac{11k^2+112k+128}{16(k+4)^{3/2}\sqrt{k+1}}\right)\right)\right).
$$

We note that $\mathcal{M}(k):=W_1(u_{\star},v_{\star},k)$ is the largest root  of the following polynomial (all its roots are real):

{\small
\begin{equation}\label{eq.pol_max}
P_k(x)= x^{3} + \frac{\left(11k^{2}+5k-3\right)x^{2}}{(k+1)^{2}} - \frac{\left(k^{4}+10k^{3}+19k^{2}+10k-3\right)x}{(k+1)^{4}} + \frac{k^{3}+8k^{2}+5k-1}{(k+1)^{6}}.
\end{equation}
}

The value $\mathcal{M}(k)$ has the following explicit representation (it follows from Vieta's trigonometric formula):

{\small\begin{equation}\label{eq_max_sonS1}
\frac{-11 k^2-5 k+3+4k \sqrt{(k+1) (31 k+4)}  \cos \left(\frac{1}{3} \arccos \left(-\frac{2761 k^2+1904 k-128}{16 \sqrt{k+1} (31 k+4)^{3/2}}\right)\right)}{3 (k+1)^2}
\end{equation}}

\begin{lemma}\label{le_poots_po1} The polynomial $P_k(x)$ has three different real roots for any positive $k$. Its largest root $\mathcal{M}(k)$ lies between
$(k+1)^{-2}$ and $1$;  $\mathcal{M}(k) \to 1$ as $k \to 0$ and  $\mathcal{M}(k) \to \frac{1}{2} \left(5 \sqrt{5}-11\right)=0.0901699...$ as $k \to \infty$.
\end{lemma}

\medskip

Based on numerous experiments, we are ready to propose the following conjecture (which is confirmed for $k=1$ by Theorem \ref{th.max_pent_1}):

\begin{conjecture}\label{con.max_pent_k}
For any positive $k$, we have the inequality  $s\leq \mathcal{M}(k)\cdot S$ for any pentagon $ABCDE$.
If $S\neq 0$, then the equality  $s= \mathcal{M}(k)\cdot S$ holds if and only if $b=c=0$, $u=u_{\star}$, $v=v_{\star}$ in a suitable parametrization.
In particular, the equality $C_2(k)= \mathcal{M}(k)$ holds.
\end{conjecture}
\bigskip

\subsection{The proof of Theorem \ref{th.max_pent_1}}
The proof of Theorem \ref{th.max_pent_1} is quite extensive and uses a number of different ideas.

Let us recall that the number
$\mathcal{M}(1)=\frac{1}{3} \sqrt{70} \cos \left(\frac{1}{3} \arccos \left(-\frac{4537}{560 \sqrt{70}}\right)\right)-\frac{13}{12}
=0.509...$
is the greatest root of the polynomial
$P_1(x)=x^3 + \frac{13}{4} x^2 - \frac{37}{16} x + \frac{13}{64}$ (recall also that $1/4<\mathcal{M}(1)<1$ by Lemma~\ref{le_poots_po1} for $k=1$). Its two other roots are
$-3.862...$ and $0.103...<1/6$.

Since the area ratio $s/S \geq 1/6$ for any convex pentagon $ABCDE$ with $S>0$, then, taking into account
Theorem~\ref{th.min_pent_k} for $k=1$, we obtain the following lemma.

\begin{lemma}\label{lem.equv.eqn}
The value $s/S$ as above satisfies the inequality $s/S \leq (<)\, \mathcal{M}(1)$ if and only if
$P_1\bigl(s/S\bigr) \leq (<)\, 0$.
\end{lemma}
\smallskip

Now, we consider all convex pentagons that are parameterized by non-negative parameters $b,c,u,v$. As was shown above, $s/S=W=\WN/\WD$,
where $\WN$ and $\WD$ are some polynomials in $b,c,u,v,k$. In order to prove Theorem \ref{th.max_pent_1} we must prove
the inequality
\begin{equation}\label{eq.ineq.3dp}
F(b,c,u,v):=64\cdot \WN ^3 + 208\cdot \WN^2\cdot \WD- 148\cdot \WN\cdot \WD^2 + 13\cdot \WD^3 \leq 0
\end{equation}
and find out all cases of equality.
\medskip

The polynomial $F=F(b,c,u,v)$ has only integer coefficients and has degree $15$ with respect to each of its variables $b,c,u,v$.
We can therefore write it as
\begin{equation}\label{eq.monom.term0}
F = \sum_{i=0}^{15} \sum_{j=0}^{15} \sum_{l=0}^{15} \sum_{m=0}^{15} A(i,j,l,m)\cdot b^i \cdot c^j \cdot u^l \cdot v^m,
\end{equation}
where the $A(i,j,l,m)$ are integers.
In fact, of the $16^4=65536$ coefficients $A(i,j,l,m)$,  $53382$ are negative, $12107$ are zero, and only  $47$ are positive.

The first idea for proving the non-positivity of $F(b,c,u,v)$ was an attempt to partition the sum in \eqref{eq.monom.term0} into several disjoint subsets, in each of which the positive terms were offset by the negative ones. This idea was used first in \cite[page 36]{Dudkin}.
Althought such a partition was not found in our case, the idea led to our first proof of Theorem~\ref{th.max_pent_1},
which turned out to be very long and involved numerous calculations.
Here we present a modified version of the proof.
It is based on the observation that inside the domain $(0, \infty)^4$, the function $F$ has no critical points.
\medskip

We consider the gradient $\nabla F =(F'_b,F'_c,F'_u,F'_v)$, the vector field $\mathcal{V}=(v,u,u,v)$ and their scalar product
\begin{equation}\label{eq.grad.fl1}
\widetilde{F}:=(\nabla F,\mathcal{V})=F'_b(b,c,u,v) \cdot v+F'_c(b,c,u,v) \cdot u +F'_u(b,c,u,v)\cdot u +F'_v(b,c,u,v)\cdot v.
\end{equation}

The polynomial $\widetilde{F}$ has degree $15$ with respect to $b$ and $c$, and degree $16$ with respect to $u$ and $v$, hence we may write
\begin{equation}\label{eq.monom.term1}
\widetilde{F} = \sum_{i=0}^{15} \sum_{j=0}^{15} \sum_{l=0}^{16} \sum_{m=0}^{16} C(i,j,l,m)\cdot b^i \cdot c^j \cdot u^l \cdot v^m.
\end{equation}
It is remarkable that only two of the $73984$ coefficients $C(i,j,l,m)$ are positive! These are $C(0,3,2,16)=26015744$ and $C(0,3,3,16)=401892352$, which can be easily confirmed by using any computer algebra system.
As Dudkin did in \cite{Dudkin}, we sequester the negative coefficients.
Let us consider

$$
\widetilde{F}_1:= \sum_{l=0}^{4}\, C(0,3,l,16)\cdot b^0 \cdot c^3 \cdot u^l \cdot v^{16}=-c^3v^{16}\cdot Q(u),
$$
where
$$
Q(u)=1905546240 u^4 - 401892352 u^3 - 26015744 u^2 + 23339008 u + 3342336.
$$
It is easy to check that the polynomial $Q(u)$ has no real roots. Therefore, $Q(u) >0$ for all $u \in \mathbb{R}$ and $\widetilde{F}_1(b,c,u,v)\leq 0$
for all real $b,u,v$ and all non-negative $c$.  Let us consider also
\begin{eqnarray*}
&&\widetilde{F}_2:=  C(5,0,1,0)\, b^5   u+C(0,5,1,0)\, c^5  u + C(5,0,0,1)\, b^5  v\\
&&+C(0,5,0,1)\, c^5  v + C(0,0,4,2)\, u^4   v^2+C(0,0,2,4)\, u^2  v^4=\\
&&-(1159680\, b^5 + 37109760\, c^5)\, u -(927744\, b^5 +29687808\, c^5)\, v\\
&& -1855488( u^2 +  v^2)\, u^2\, v^2.
\end{eqnarray*}
Obviously,
$$
\widetilde{F}(b,c,u,v)\leq \widetilde{F}_1(b,c,u,v)+\widetilde{F}_2(b,c,u,v)\leq -(b^5+c^5)\, (u+v)-( u^2 +  v^2)\, u^2\, v^2 \leq 0.
$$
Moreover, $\widetilde{F}(b,c,u,v)=0$ implies either $u=v=0$ or $b=c= u\cdot v=0$.
It is easy to check that in fact $\widetilde{F}(b,c,u=0,v=0)=0$,  $\widetilde{F}(b=0,c=0,u=0,v)=0$, and $\widetilde{F}(b=0,c=0,u,v=0)=0$.
\medskip

Therefore, we have proved the following result.

\begin{prop}\label{prop.grad.1} The function $F(b,c,u,v)$ decreases along connected parts of the integral trajectories of the vector field $\mathcal{V}=(v,u,u,v)$, situated in $[0,\infty)^4$.
\end{prop}

\medskip

An integral curve of the field $\mathcal{V}(v, u, u, v)$ in $\mathbb{R}^4$ with coordinates $(b, c, u, v)$
through the initial point $(b_0, c_0, u_0, v_0)$ is as follows:
\begin{equation}\label{eq.int.cur.1}
b = b_0 + v_0 (e^{t} - 1),\quad
c = c_0 + u_0 (e^{t} - 1),\quad
u = u_0 e^{t},\quad v = v_0 e^{t}.
\end{equation}

It is obvious that the complete integral curves are open rays (parts of straight lines)
emanating from the points \((b,c,u,v)=(b_0-v_0,\,c_0-u_0,\,0,\,0)\).

We consider points of the integral curve \eqref{eq.int.cur.1}
in the interval $(t_0,\infty)$, where
$t_0$ is the minimal element in $\mathbb{R} \cup \{-\infty\}$ such that
all values $ b(t),c(t),u(t),v(t)$ are non-negative for any $t>t_0$.

We know that
$F\bigl(b(t_0),c(t_0),u(t_0),v(t_0)\bigr) \geq F(b_0,c_0,u_0,v_0)$.
Therefore, the inequality $F\bigl(b(t_0),c(t_0),u(t_0),v(t_0)\bigr)\leq (<)\, 0$ implies
$F(b_0,c_0,u_0,v_0)\leq (<)\, 0$.

Now, if $t_0=-\infty$ then $u(t_0)=v(t_0)=0$.
But in the case when $t_0>-\infty$, i.e. $t_0 \in \mathbb{R}$, we have either $b(t_0)=0$ or $c(t_0)=0$.
The case $b(t_0)=c(t_0)=0$ is a partial case of both of these cases.

Therefore, we should consider three cases:
$$
{\bf 1)}\,\, u = v = 0, \qquad {\bf 2)}\,\,  b = 0, \qquad {\bf 3)}\,\,  c = 0.
$$
The initial point on the integral curve for non-negative variables can be only of these three types.
Recall that for $u=v=0$ we in fact get the case of non-favorable pentagons.
\smallskip

\subsection{The case $u=v=0$.}

If $u = v = 0$, then we should prove that $F(b, c, 0, 0) \leq 0$ for any non-negative $b$ and $c$.
It is easy to get that
$$
F(b,c,u=0,v=0)=-8(2c + b)^6\cdot \Fuv(b,c)
$$
where
{\small
\begin{eqnarray*}
\Fuv(b,c)\!\! &=&\!\! 32768 b^9 + 1597440 b^8 + 8398848 b^7 + 19491328 b^6 + 25035520 b^5  \\
&& + 19058304 b^4+ 8580800 b^3 + 2147520 b^2 + 255808 b + 9664 \\
&&+ \bigl(24576 b^9 + 952320 b^8 + 12037632 b^7 + 45048704 b^6 + 79797568 b^5 + 77275488 b^4\bigr.\\
&& \bigl. + 42305360 b^3 + 12651312 b^2 + 1852272 b + 99568\bigr) c \\
&& + \bigl(6144 b^9 + 225792 b^8 + 4571008 b^7 + 33330656 b^6 + 89863440 b^5 + 116243768 b^4\bigr.\\
&& \bigl. + 78765988 b^3 + 27835012 b^2 + 4740012 b + 302340\bigr) c^2 \\
&& + \bigl(512 b^9 + 34176 b^8 + 715168 b^7 + 9300200 b^6 + 44306620 b^5 + 83207202 b^4 \bigr.\\
&& \bigl.+ 72547247 b^3 + 30527917 b^2 + 5945465 b + 428237\bigr) c^3 \\
&&+ \bigl(3072 b^8 + 79104 b^7 + 1098496 b^6 + 9580240 b^5 + 29711116 b^4 \bigr.\\
&& \bigl.+ 35594544 b^3 + 18172307 b^2 + 4032018 b + 321531\bigr) c^4 \\
&&+ \bigl(7680 b^7 + 97920 b^6 + 898080 b^5 + 5054392 b^4 + 9247672 b^3 \bigr.\\
&& \bigl.+ 5882892 b^2 + 1489765 b + 130381\bigr) c^5 \\
&&+ \bigl(10240 b^6 + 69120 b^5 + 384256 b^4 + 1199840 b^3 + 979064 b^2 + 284768 b + 27313\bigr) c^6 \\
&&+ 2(1+4b)(960 b^4 + 3168 b^3 + 8612 b^2 + 7650 b + 1401) c^7 \\
&&+ 12(16 b^2 + 20 b + 13)(1+4b)^2 c^8 + 8(1+4b)^3 c^9.
\end{eqnarray*}}
It is clear that $\Fuv(b,c)>0$ for all non-negative $b$ and $c$. This implies that $F(b,c,0,0)=0$  for $b,c \geq 0$ if and only if $b=c=0$.
Hence, we have proved the following result.

\begin{lemma}\label{lem.Fuv}
We have $F(b,c,0,0)<0$ for all nonnegative $b$ and $c$ with $b+c>0$.  And we have $F(0,0,0,0)=0$.
\end{lemma}

\smallskip

\subsection{The case $b=0$}
Let us consider
$$
\Fb=\Fb\,(c,u,v):=F(b=0,c,u,v).
$$
We need to prove that $\Fb\,(c,u,v)\leq 0$ for all non-negative $c,u,v$ and find all cases of the corresponding equality.

It is easy to check that degree of $\Fb$ with respect $c$, $u$, or $v$ is $15$.
We consider $\Fb$ as a sum of its terms:
\begin{equation}\label{eq.monom.term2}
\Fb(c,u,v) = \sum_{j=0}^{15} \sum_{l=0}^{15} \sum_{m=0}^{15} D(j,l,m)\cdot c^j \cdot u^l \cdot v^m.
\end{equation}
It is remarkable that only $27$ of the $16^3=4096$ coefficients $D(j,l,m)$ of $F_b$ are positive. Note that $j=0$ for $15$ such coefficients and
$m=15$ for the other $12$ coefficients. It is reasonable to consider
\begin{equation}\label{eq.monom.term3}
\tilde{\Fb}(c,u,v) =\sum_{l=0}^{15} \sum_{m=0}^{15} D(0,l,m)\cdot c^0 \cdot u^l \cdot v^m
+
\sum_{j=1}^{15} \sum_{l=0}^{15} D(j,l,15)\cdot c^j \cdot u^l \cdot v^{15}.
\end{equation}
It is clear that $\tilde{\Fb}(c,u,v)\leq (<)\, 0$ implies  $\Fb(c,u,v)\leq (<)\, 0$.

The following polynomial is very important for our goals:
\begin{eqnarray}\label{eq.pol1}\notag
&&\operatorname{Pol}_1(u,v) = u^6 (v+1)^3 + u^5 (12v^4 - 6v^3 - 36v^2 - 6v + 12) \\\notag
&&+ u^4 (48v^5 - 180v^4 - 685v^3 - 397v^2 + 225v + 165) \\
&&+ u^3 (64v^6 - 384v^5 - 1480v^4 + 364v^3 + 4176v^2 + 3772v + 1000) \\\notag
&&+ u^2 (192v^6 + 2016v^5 + 11288v^4 + 25287v^3 + 25961v^2 + 12405v + 2243) \\\notag
&&+ u (192v^6 + 5376v^5 + 21372v^4 + 34234v^3 + 26676v^2 + 10090v + 1484) \\\notag
&&+ 64v^6 + 2928v^5 + 8796v^4 + 10501v^3 + 6017v^2 + 1607v + 151.\notag
\end{eqnarray}

Note that
$$
\Fb(0,u,v)=\sum_{l=0}^{15} \sum_{m=0}^{15} D(0,l,m)\cdot c^0 \cdot u^l \cdot v^m=-64(2u + 1)^6u^3v^3(v + 2)^6\cdot \operatorname{Pol}_1(u,v).
$$

$$
\sum_{j=0}^{15} \sum_{l=0}^{15} D(j,l,15)\cdot c^j \cdot u^l=-64(2u + 1)^6(c + 1)^3(c + 2)^6\cdot \operatorname{Pol}_2 (c,u),
$$
where $\operatorname{Pol}_2(c,u)=u^6\cdot c^6 \cdot \operatorname{Pol}_1\bigl(c^{-1},u^{-1}\bigr)$.

$$
\tilde{\Fb}(c,u,v)=-64(2u + 1)^6\cdot \operatorname{Pol}_3(c,u,v),
$$
where
{\small\begin{eqnarray}\label{eq.pol3}\notag
&&\operatorname{Pol}_3(c,u,v)=\\\notag
&&v^3u^3(v + 2)^6\cdot \operatorname{Pol}_1(u,v) + (c + 1)^3(c + 2)^6\cdot
\operatorname{Pol}_2(c,u)\cdot v^{15} - 64u^3(u + 1)^3v^{15}\\
&&=v^3u^3(v + 2)^6\cdot \operatorname{Pol}_1(u,v) + (c + 1)^3(c + 2)^6\cdot u^6\cdot c^6 \cdot \operatorname{Pol}_1\bigl(c^{-1},u^{-1}\bigr) \cdot v^{15}\\
&& - 64u^3(u + 1)^3v^{15}.\notag
\end{eqnarray}}
It is easy to check that
$$
\operatorname{Pol}_3(c=0,u,v)=  (v + 2)^6v^3u^3\cdot \operatorname{Pol}_1(u,v).
$$
\smallskip

We are going to prove that $\operatorname{Pol}_3(c,u,v)\geq 0$ (which implies $\tilde{\Fb}(c,u,v)\leq 0$) for all non-negative $c,u,v$.
\medskip

First we establish the following important result.

\begin{lemma}\label{lem.pol1}
The minimal value of $\operatorname{Pol}_1(u,v)$ on $[0,\infty)^2$ is $0$ and it is achieved at the point
$(u,v)=(u_{\star},v_{\star})$, where
$v_{\star} = \frac{1}{3}\left(1 + 4\sqrt{\frac{5}{2}} \cos\left(\frac{1}{3}\arccos\left(\frac{251}{16\cdot 5^{3/2}\sqrt{2}}\right)\right)\right)=2.4396...$
and
$u_{\star} = 4 \cdot v_{\star}+ 3 = 12.7587...$.
\end{lemma}

\begin{proof}
There are $16$ critical points of $\operatorname{Pol}_1(u,v)$ on $\mathbb{R}^2$, they can be found using Gr{\"{o}}bner bases.
Only two of these critical points
lie in our domain $(0,\infty)^2$.
One of these points is $(u_0,v_0)=(9.813069260..., 1.703267315...)$ with
$\operatorname{Pol}_1(u_0,v_0)=14086153.66...$. The second such point is $(u,v)=(u_{\star},v_{\star})$ with $\operatorname{Pol}_1(u_{\star},v_{\star})=0$.
It is easy to see that
$$
\operatorname{Pol}_1(u=0,v)=64 v^6+2928 v^5+8796 v^4+10501 v^3+6017 v^2+1607 v+151>0
$$
for all $v\geq 0$ and
$$
\operatorname{Pol}_1(u,v=0)=u^6+12 u^5+165 u^4+1000 u^3+2243 u^2+1484 u+151>0
$$
for all  $u\geq 0$.

Now it suffices to prove that there are $u_1>0$ and $v_1>0$ such that $\operatorname{Pol}_1(u,v)>0$ if $u\geq u_1$ and $v\geq 0$ or $u \geq 0$ and $v\geq v_1$.

Indeed, in this case, the minimal value $\operatorname{m}_{\star}$ of $\operatorname{Pol}_1(u,v)$ on the compact set $\operatorname{R}_{\star}:=[0,u_1]\times [0,v_1]$
does exist and it is achieved at some points $(\tilde{u},\tilde{v})\in \operatorname{R}_{\star}$. Since $\operatorname{Pol}_1$ is positive
on the boundary of $\operatorname{R}_{\star}$ ($\operatorname{Pol}_1(u=0,v)>0$, $\operatorname{Pol}_1(u,v=0)>0$, ($\operatorname{Pol}_1(u=u_1,v)>0$, $\operatorname{Pol}_1(u,v=v_1)>0$ by the above observations) and $\operatorname{Pol}_1(u_{\star},v_{\star})=0$,
then $\operatorname{Pol}_1(\tilde{u},\tilde{v})\leq 0$ and $(\tilde{u},\tilde{v})\in (0,u_1)\times (0,v_1)$. In particular, $(\tilde{u},\tilde{v})$ is one of the critical points with positive coordinates for $\operatorname{Pol}_1$. Hence, $(\tilde{u},\tilde{v})=(u_{\star},v_{\star})$ and $\operatorname{m}_{\star}=0$.

Since  $\operatorname{Pol}_1(u,v)>0$ if $u\geq u_1$ and $v\geq 0$ or $u \geq 0$ and $v\geq v_1$, then the point $(u_{\star},v_{\star})$ is the unique point of the minimal value of $\operatorname{Pol}_1$ on the set $[0,\infty)^2$.

Now, we use the following equality:
\[
\begin{aligned}
\operatorname{Pol}_1(u,v) = &\; 64(u+1)^3 v^6 + 48(u^2 - 10u + 61)(u+1)^2 v^5 \\
&+ 4(u+1)\bigl(3u^4 - 48u^3 - 322u^2 + 3144u + 2199\bigr) v^4 \\
&+ \bigl(u^6 - 6u^5 - 685u^4 + 364u^3 + 25287u^2 + 34234u + 10501\bigr) v^3 \\
&+ \bigl(3u^6 - 36u^5 - 397u^4 + 4176u^3 + 25961u^2 + 26676u + 6017\bigr) v^2 \\
&+ \bigl(3u^6 - 6u^5 + 225u^4 + 3772u^3 + 12405u^2 + 10090u + 1607\bigr) v \\
&+ \bigl(u^6 + 12u^5 + 165u^4 + 1000u^3 + 2243u^2 + 1484u + 151\bigr).
\end{aligned}
\]
It is easy to check that for any $0\leq i \leq 6$,
the polynomial coefficient $Q_i(u)$ of $v^i$ in this equality is positive for $u>u_1:=28.5$.
Therefore,  $\operatorname{Pol}_1(u,v)>0$ if $u>u_1$ and $v\geq 0$. Now, we consider another representation:
\[
\begin{aligned}
\operatorname{Pol}_1(u,v) = & (v+1)^3u^6 + (12v^4-6v^3-36v^2-6v+12)u^5 \\
& + (48v^5-180v^4-685v^3-397v^2+225v+165)u^4 \\
& + (64v^6-384v^5-1480v^4+364v^3+4176v^2+3772v+1000)u^3 \\
& + (192v^6+2016v^5+11288v^4+25287v^3+25961v^2+12405v+2243)u^2 \\
& + (192v^6+5376v^5+21372v^4+34234v^3+26676v^2+10090v+1484)u \\
& + (64v^6+2928v^5+8796v^4+10501v^3+6017v^2+1607v+151).
\end{aligned}
\]
It is easy to check that for any $0\leq i \leq 6$, the polynomial coefficient $R_i(v)$ of $u^i$ in this equality is positive for $v>v_1:=8.6$.
Therefore,  $\operatorname{Pol}_1(u,v)>0$ if $u\geq 0$ and $v> v_1$.
The lemma is proved.
\end{proof}

\begin{lemma}\label{lem.pol4}
The polynomial  $\operatorname{Pol}_4(u,v):=(v + 2)^6\cdot \operatorname{Pol}_1(u,v) - 64(u + 1)^3v^{12}$
is positive for all $v \geq 0$ and all $0\leq u\leq u_2:=8.1$.
\end{lemma}

\begin{proof} It is easy to check that
{\small\[
\begin{aligned}
&\operatorname{Pol}_4(u,v)= (48u^4 + 384u^3 + 4320u^2 + 7680u + 3696) v^{11} \\
&+ (12u^5 + 396u^4 - 2248u^3 + 47000u^2 + 97404u + 47772) v^{10} \\
&+ (u^6 + 138u^5 + 35u^4 - 30196u^3 + 312423u^2 + 643978u + 301973) v^9 \\
&+ (15u^6 + 612u^5 - 11737u^4 - 126336u^3 + 1375325u^2 + 2626044u + 1143629) v^8 \\
&+ (99u^6 + 1122u^5 - 62919u^4 - 240948u^3 + 4167941u^2 + 7130866u + 2826239) v^7 \\
&+ (377u^6 - 300u^5 - 164539u^4 - 69768u^3 + 8863163u^2 + 13374324u + 4737927) v^6 \\
&+ (912u^6 - 5112u^5 - 243928u^4 + 685104u^3 + 13290176u^2 + 17555016u + 5457416) v^5 \\
&+ (1452u^6 - 9264u^5 - 192420u^4 + 1640928u^3 + 13927556u^2 + 16046416u + 4289396) v^4 \\
&+ (1520u^6 - 6816u^5 - 39664u^4 + 1890368u^3 + 9938960u^2 + 9971808u + 2237168) v^3 \\
&+ (1008u^6 - 576u^5 + 57392u^4 + 1231488u^3 + 4581584u^2 + 4000704u + 729872) v^2 \\
&+ (384u^6 + 1920u^5 + 46080u^4 + 433408u^3 + 1224576u^2 + 930688u + 131840) v \\
&+ 64u^6 + 768u^5 + 10560u^4 + 64000u^3 + 143552u^2 + 94976u + 9664.
\end{aligned}
\]}
It is easy to check that for any $0\leq i \leq 11$, the polynomial coefficient $S_i(u)$ of $v^i$ in this equality is positive for $u\in [0,u_2]$.
Therefore,  $\operatorname{Pol}_4(u,v)>0$ if $0\leq u\leq u_2$ and $v\geq 0$.
The lemma is proved.
\end{proof}

\begin{lemma}\label{lem.pol5}
The polynomial
$$
\operatorname{Pol}_5(c,u):=
(c + 1)^3(c + 2)^6u^6c^6\cdot \operatorname{Pol}_1(c^{-1},u^{-1}) - 64(u + 1)^3u^3
$$
is positive for all $c > 0$ and all $u\geq u_3:=1.6$. Moreover, $\operatorname{Pol}_5(0,u)=0$ for all $u$.
\end{lemma}

\begin{proof} It is easy to check (for $c>0$) that
{\small\[
\begin{aligned}
&c^{-1}\cdot\operatorname{Pol}_5(c,u)= (151u^6 + 1607u^5 + 6017u^4 + 10501u^3 + 8796u^2 + 2928u + 64)\,c^{14} \\
& + (3749u^6 + 34195u^5 + 116931u^4 + 191749u^3 + 153312u^2 + 49296u + 1152)\,c^{13} \\
& + (39452u^6 + 322848u^5 + 1021784u^4 + 1578396u^3 + 1202672u^2 + 372528u + 9408)\,c^{12} \\
& + (238488u^6 + 1794596u^5 + 5302924u^4 + 7727712u^3 + 5599760u^2 + 1665936u + 46080)\,c^{11} \\
& + (934402u^6 + 6554414u^5 + 18176738u^4 + 24991318u^3 + 17174328u^2 + 4890960u + 150720)\,c^{10} \\
& + (2519758u^6 + 16588926u^5 + 43259926u^4 + 56027814u^3 + 36369424u^2 + 9877104u + 346752)\,c^{9} \\
& + (4823420u^6 + 29850912u^5 + 73090336u^4 + 88800356u^3 + 54121120u^2 + 13955088u + 575296)\,c^{8} \\
&+ (6640132u^6 + 38493056u^5 + 87963352u^4 + 99410556u^3 + 56325552u^2 + 13718064u + 693504)\,c^{7} \\
& + (6570319u^6 + 35323587u^5 + 74348869u^4 + 76878141u^3 + 39769804u^2 + 9093888u + 602880)\,c^{6} \\
& + (4611365u^6 + 22537447u^5 + 42536735u^4 + 38860781u^3 + 17648080u^2 + 3769920u + 368640)\,c^{5} \\
& + (2233424u^6 + 9547480u^5 + 15232720u^4 + 11219096u^3 + 3954384u^2 + 804096u + 150528)\,c^{4} \\
& + (713564u^6 + 2464404u^5 + 2814548u^4 + 1059996u^3 - 9088u^2 + 29952u + 36864)\,c^{3} \\
& + (140976u^6 + 326320u^5 + 83088u^4 - 244272u^3 - 151744u^2 - 6144u + 4096)\,c^{2} \\
& + (16176u^6 + 15120u^5 - 36208u^4 - 45136u^3 - 6912u^2 + 3072u)\,c \\
&+ (1152u^6 + 768u^5 - 1152u^4 + 768u^2).
\end{aligned}
\]}

It is easy to check that for any $0\leq i \leq 14$, the polynomial $T_i(u)$ before $c^i$ in this equality is positive for $u>u_3$.
Therefore,  $\operatorname{Pol}_5(c,u)>0$ if $u>u_3$ and $c> 0$. It is easy to see that $\operatorname{Pol}_5(0,u)=0$ for all $u$.
The lemma is proved.
\end{proof}

\begin{lemma}\label{lem.pol3}
The polynomial  $\operatorname{Pol}_3(c,u,v)$ is nonnegative for all non-negative $c,u,v$.
The equality $\operatorname{Pol}_3(c,u,v)=0$ implies that $u\cdot v \cdot c=0$.
\end{lemma}

\begin{proof} Let us consider any  $c\geq 0$ and any $v \geq 0$.
Suppose that $0\leq u\leq u_2=8.1$. By Lemma \ref{lem.pol4} we have
$\operatorname{Pol}_4(u,v)=(v + 2)^6\cdot \operatorname{Pol}_1(u,v) - 64(u + 1)^3v^{12}>0$.
By Lemma~\ref{lem.pol1} we have $\operatorname{Pol}_1(u,v)\geq 0$.

Therefore, we have
\begin{eqnarray*}
\operatorname{Pol}_3(c,u,v)&=& v^3u^3\cdot \Bigl( (v + 2)^6\cdot \operatorname{Pol}_1(u,v)- 64(u + 1)^3v^{12} \Bigr)\\
&&+(c + 1)^3(c + 2)^6\cdot u^6\cdot c^6 \cdot \operatorname{Pol}_1\bigl(c^{-1},u^{-1}\bigr) \cdot v^{15}\geq 0.
\end{eqnarray*}
In this case $\operatorname{Pol}_3(c,u,v)=0$ implies $u\cdot v =0$.

Now suppose that $u\geq u_3:=1.6$.
According to Lemma \ref{lem.pol5} we have
$$
(c + 1)^3(c + 2)^6u^6c^6\cdot \operatorname{Pol}_1(c^{-1},u^{-1})) - 64(u + 1)^3u^3 \geq 0
$$
(and even $>0$ for $c>0$).
According to Lemma~\ref{lem.pol1} we have $\operatorname{Pol}_1(u,v)\geq 0$.

Therefore, we have
\begin{eqnarray*}
\operatorname{Pol}_3(c,u,v)&=& v^3u^3\cdot (v + 2)^6\cdot \operatorname{Pol}_1(u,v)\\
&&+ \Bigl( (c + 1)^3(c + 2)^6\cdot u^6\cdot c^6 \cdot \operatorname{Pol}_1\bigl(c^{-1},u^{-1}\bigr) - 64(u + 1)^3u^3 \Bigr)\cdot v^{15}\geq 0.
\end{eqnarray*}
In this case $\operatorname{Pol}_3(c,u,v)=0$ implies  either $c=0$ and $(u,v)=(u_{\star},v_{\star})$ or $u\cdot v =0$. Since $[0,\infty)=[0,8.1]\cup [1.6,\infty)$, the lemma is proved.
\end{proof}

\subsection{The case $c=0$}
Let us consider
$$
\Fc=\Fc\,(b,u,v):=F(b,c=0,u,v).
$$
We need to prove that $\Fc\,(b,u,v)\leq 0$ for all non-negative $b,u,v$ and find all cases of the corresponding equality.

It is easy to check that the degree of $\Fc$ with respect $b$, $u$, or $v$ is $15$.
We consider $\Fc$ as a sum of its terms:
\begin{equation}\label{eq.monom.term4}
\Fc\,(b,u,v) = \sum_{i=0}^{15} \sum_{l=0}^{15} \sum_{m=0}^{15} E(i,l,m)\cdot b^i \cdot u^l \cdot v^m.
\end{equation}
Again it is remarkable, that only $33$ of the  $16^3=4096$ coefficients  $E(i,l,m)$ of $F_c$ are positive. Note that $i=0$ for $15$ such coefficients and
$l=15$ for the other $18$ coefficients. It is reasonable to consider
\begin{equation}\label{eq.monom.term5}
\tilde{\Fc}\,(b,u,v) =\sum_{l=0}^{15} \sum_{m=0}^{15} E(0,l,m)\cdot b^0 \cdot u^l \cdot v^m
+
\sum_{i=1}^{15} \sum_{m=0}^{15} E(i,15,m)\cdot b^i \cdot u^{15} \cdot v^{m}.
\end{equation}
It is clear that $\tilde{\Fc}\,(b,u,v)\leq (<)\, 0$ implies  $\Fc\,(b,u,v)\leq (<)\, 0$.

Note that
$$
\Fc\,(0,u,v)=\sum_{l=0}^{15} \sum_{m=0}^{15} E(0,l,m)\cdot b^0 \cdot u^l \cdot v^m=-64(v + 2)^6u^3v^3(2u + 1)^6 \cdot \operatorname{Pol}_1(u,v),
$$
$$
\sum_{i=0}^{15} \sum_{m=0}^{15} E(i,15,m)\cdot b^i \cdot v^m=-64(v + 2)^6(b + 1)^3(2b + 1)^6\cdot \operatorname{Pol}_6 (b,v),
$$
where $\operatorname{Pol}_6(b,v)=b^6\cdot v^6 \cdot \operatorname{Pol}_1\bigl(v^{-1},b^{-1}\bigr)$.

$$
\tilde{\Fc}(b,u,v)=-64(v + 2)^6\cdot \operatorname{Pol}_7(b,u,v),
$$
where
{\small\begin{eqnarray}\label{eq.pol7}\notag
&&\operatorname{Pol}_7(b,u,v)=\\\notag
&&v^3u^3(2u+1)^6\cdot \operatorname{Pol}_1(u,v) + (b + 1)^3(2b + 1)^6\cdot
\operatorname{Pol}_6(b,v)\cdot u^{15} - 64v^3(v + 1)^3u^{15}\\
&&=v^3u^3(2u+1)^6\cdot \operatorname{Pol}_1(u,v) +  (b + 1)^3(2b + 1)^6\cdot b^6\cdot v^6 \cdot \operatorname{Pol}_1\bigl(v^{-1},b^{-1}\bigr) \cdot u^{15}\\
&& - 64v^3(v + 1)^3u^{15}.\notag
\end{eqnarray}}

It is easy to check that
$$
\operatorname{Pol}_7(b=0,u,v)=  u^3v^3(2u + 1)^6\cdot \operatorname{Pol}_1(u,v).
$$
\bigskip
We are going to prove that $\operatorname{Pol}_7(b,u,v)\geq 0$ (which implies $\tilde{\Fc}(b,u,v)\leq 0$) for all non-negative $b,u,v$.
\medskip
The following two lemmas can be easily proved.

\begin{lemma}\label{lem.pol8}
The polynomial  $\operatorname{Pol}_8(u,v):=(2u + 1)^6\cdot \operatorname{Pol}_1(u,v) - 64(v + 1)^3u^{12}$
is positive for all $u \geq 0$ and all $0\leq v \leq v_2=0.59$.
\end{lemma}

\begin{proof} It is easy to check that
{\small\[
\begin{aligned}
&\operatorname{Pol}_8(u,v)=(768v^4 - 192v^3 - 1728v^2 + 192v + 960)\,u^{11} \\
& + (3072v^5 - 9216v^4 - 44752v^3 - 31600v^2 + 13968v + 13104)\,u^{10} \\
& + (4096v^6 - 15360v^5 - 126400v^4 - 109504v^3 + 182880v^2 + 283648v + 98720)\,u^9 \\
& + (24576v^6 + 66816v^5 + 396992v^4 + 1522956v^3 + 2362436v^2 + 1571364v + 377132)\,u^8 \\
& + (64512v^6 + 646656v^5 + 3151824v^4 + 7023492v^3 + 7628372v^2 + 3968476v + 792764)\,u^7 \\
& + (97280v^6 + 1644864v^5 + 7128032v^4 + 13330941v^3 + 12381431v^2 + 5634279v + 1002957)\,u^6 \\
& + (92928v^6 + 2152512v^5 + 8533244v^4 + 14291886v^3 + 11957024v^2 + 4943958v + 806024)\,u^5 \\
& + (58368v^6 + 1679280v^5 + 6189900v^4 + 9518583v^3 + 7319615v^2 + 2789869v + 420425)\,u^4 \\
& + (24128v^6 + 814848v^5 + 2823656v^4 + 4038008v^3 + 2878988v^2 + 1015152v + 141116)\,u^3 \\
& + (6336v^6 + 242208v^5 + 795512v^4 + 1066155v^3 + 707093v^2 + 229905v + 29111)\,u^2 \\
& + (960v^6 + 40512v^5 + 126924v^4 + 160246v^3 + 98880v^2 + 29374v + 3296)\,u \\
& + 64v^6 + 2928v^5 + 8796v^4 + 10501v^3 + 6017v^2 + 1607v + 151.
\end{aligned}
\]}

It is easy to check that for any $0\leq i \leq 11$, the polynomial $S_i(v)$ before $u^i$ in this equality is positive for $v\in [0,v_2]$.
Therefore,  $\operatorname{Pol}_8(u,v)>0$ if  $u\geq 0$ and $0\leq v\leq v_2$.
The lemma is proved.
\end{proof}

\begin{lemma}\label{lem.pol9}
The polynomial
$$
\operatorname{Pol}_9(b,v):=
(b + 1)^3(2b + 1)^6b^6v^6\cdot \operatorname{Pol}_1(v^{-1},b^{-1})) - 64(v + 1)^3v^3
$$
is positive for all $b > 0$ and all $v\geq v_3:=0.12$. Moreover, $\operatorname{Pol}_9(0,v)=0$ for all $v$.
\end{lemma}

\begin{proof} It is easy to check that
{\small\[
\begin{aligned}
&b^{-1}\cdot\operatorname{Pol}_9(b,v)= (9664v^6 + 94976v^5 + 143552v^4 + 64000v^3 + 10560v^2 + 768v + 64) b^{14} \\
& + (160832v^6 + 1215616v^5 + 1655232v^4 + 625408v^3 + 77760v^2 + 4224v + 576) b^{13} \\
& + (1154384v^6 + 7077696v^5 + 8685968v^4 + 2723712v^3 + 227312v^2 + 7488v + 2352) b^{12} \\
& + (4831968v^6 + 24860960v^5 + 27500992v^4 + 6949056v^3 + 281312v^2 - 2016v + 5760) b^{11} \\
& + (13322356v^6 + 58894640v^5 + 58713764v^4 + 11439904v^3 - 93156v^2 - 29520v + 9420) b^{10} \\
& + (25766980v^6 + 99610392v^5 + 89471308v^4 + 12510480v^3 - 882788v^2 - 53928v + 10836) b^9 \\
& + (36215531v^6 + 124150428v^5 + 100455319v^4 + 8798696v^3 - 1513247v^2 - 50244v + 8989) b^8 \\
& + (37701664v^6 + 115965302v^5 + 84555514v^4 + 3245988v^3 - 1480740v^2 - 24378v + 5418) b^7 \\
& + (29293543v^6 + 81696630v^5 + 53758813v^4 - 373380v^3 - 938039v^2 - 2034v + 2355) b^6 \\
& + (16949504v^6 + 43289032v^5 + 25805384v^4 - 1201816v^3 - 388472v^2 + 5040v + 720) b^5 \\
& + (7210817v^6 + 17038336v^5 + 9278185v^4 - 712792v^3 - 97629v^2 + 3384v + 147) b^4 \\
& + (2196560v^6 + 4857870v^5 + 2457914v^4 - 223284v^3 - 10396v^2 + 1062v + 18) b^3 \\
& + (456441v^6 + 959422v^5 + 466575v^4 - 35724v^3 + 1367v^2 + 174v + 1) b^2 \\
& + (59052v^6 + 121020v^5 + 60536v^4 - 904v^3 + 540v^2 + 12v) b \\
& + 3888v^6 + 8256v^5 + 4896v^4 + 576v^3 + 48v^2.
\end{aligned}
\]}

It is easy to check that for any $0\leq i \leq 14$, the polynomial $T_i(v)$ before $b^i$ in this equality is positive for $v>v_3$.
Therefore,  $\operatorname{Pol}_9(b,v)>0$ if $v>v_3$ and $b\geq 0$. Obviously, $\operatorname{Pol}_9(0,v)=0$ for all $v$.
The lemma is proved.
\end{proof}

Since any non-negative $v$ satisfies at least one of the inequalities  $0\leq v \leq v_2=0.59$ or $v\geq v_3:=0.12$, the above two lemmas and \eqref{eq.pol7} imply the following result.

\begin{lemma}\label{lem.pol7}
The polynomial  $\operatorname{Pol}_7(b,u,v)$ is nonnegative for all non-negative $b,u,v$.
The equality $\operatorname{Pol}_7(b,u,v)=0$ implies that $u\cdot v \cdot b=0$.
\end{lemma}

\begin{proof} Let us consider any  $b\geq 0$ and any $u \geq 0$.
Suppose that $0\leq v\leq v_2=0.59$ By Lemma \ref{lem.pol8} we have
$\operatorname{Pol}_8(u,v):=(2u + 1)^6\cdot \operatorname{Pol}_1(u,v) - 64(v + 1)^3u^{12}\geq 0$.
By Lemma~\ref{lem.pol1} we have $\operatorname{Pol}_1(u,v)\geq 0$.

Therefore, we have
\begin{eqnarray*}
\operatorname{Pol}_7(b,u,v)&=& v^3u^3\cdot \Bigl( (2u + 1)^6\cdot \operatorname{Pol}_1(u,v) - 64(v + 1)^3u^{12} \Bigr)\\
&&+(b + 1)^3(2b + 1)^6\cdot b^6\cdot v^6 \cdot \operatorname{Pol}_1\bigl(v^{-1},b^{-1}\bigr) \cdot u^{15}\geq 0.
\end{eqnarray*}
In this case $\operatorname{Pol}_7(b,u,v)=0$ implies $u\cdot v =0$.

Now suppose that $v\geq v_3:=0.12$.
By Lemma \ref{lem.pol9} we have
$$
(b + 1)^3(2b + 1)^6b^6v^6\cdot \operatorname{Pol}_1(v^{-1},b^{-1})) - 64(v + 1)^3v^3 \geq 0
$$
(and even $>0$ for $b>0$).
By Lemma~\ref{lem.pol1} we have $\operatorname{Pol}_1(u,v)\geq 0$.

Therefore, we have
\begin{eqnarray*}
\operatorname{Pol}_7(b,u,v)&=&v^3u^3\cdot (2u + 1)^6 \cdot \operatorname{Pol}_1(u,v)\\
&&+ \Bigl( (b + 1)^3(2b + 1)^6b^6v^6\cdot \operatorname{Pol}_1(v^{-1},b^{-1})) - 64(v + 1)^3v^3 \Bigr)\cdot u^{15}\geq 0.
\end{eqnarray*}
In this case $\operatorname{Pol}_7(b,u,v)=0$ implies  either $b=0$ and $(u,v)=(u_{\star},v_{\star})$ or $u\cdot v =0$. Since $[0,\infty)=[0,0.59]\cup [0.12,\infty)$, the lemma is proved.
\end{proof}

\medskip

Taking into account Lemma \ref{lem.Fuv}, Lemma \ref{lem.pol3}, and Lemma \ref{lem.pol7}, we obtain {\bf the proof of Theorem \ref{th.max_pent_1}}.

\medskip

We hope that, over time, someone will be able to find a new approach that will significantly simplify the proof of
Theorem~\ref{th.max_pent_1}
and help establish the validity of Conjecture~\ref{con.max_pent_k}.

\section{Conclusion}

A similar version of Popoviciu's problem (including a generalized one) can be considered for a convex $n$-gon $ABCDEF...$, $n \geq 6$.
It is worth noting the observation given in \cite{Kiz}:

The lower bound is one and the same for all $n\geq 4$:
$$
\frac{1}{(k+1)(k^2+k+1)}\cdot S \leq s
$$
for the generalized version of the problem.

The upper bound becomes trivial, since in the case of degeneration into a triangle $A=B$, $C=D$, and $E=F=\dots$,
the equality $s=S$ holds (both polygons degenerate into the same triangle).

\vspace{20mm}


\vspace{25mm}

\begin{thebibliography}{99}



\bibitem{AAA2009}
J.M.~Ash, M.A.~Ash, P.F.~Ash,
{\sl Constructing a quadrilateral inside another one,} The Mathematical Gazette, 93(528), (2009) 522--532, see also arXiv:0704.2716.



\bibitem{Dudkin}
F.A.~Dudkin,
{\sl Popoviciu's problem for a convex pentagon,}  Tr. Rubtsovsk. Ind. Inst., 12  (2003), 31--38 (in Russian), {\bf Zbl.}1036.52002.


\bibitem{Kiz}
K.O.~Kizbikenov,
{\sl Popoviciu's problem for a convex pentagon},
Vestnik Altaiskogo Gosudarstvennogo Pedagogiceskogo Universiteta, 20 (2014), 16--23  (in Russian),
\url{https://journals-altspu.ru/vestnik/article/view/3}


\bibitem{Mabry}
R.~Mabry,
{\sl Crosscut convex quadrilaterals},
Math. Mag., 84(1) (2011), 16--25, {\bf Zbl.}1227.51015, {\bf MR}2793173.



\bibitem{Nikk}
Yu.G.~Nikonorov,
{\sl Some problems of Euclidean geometry,}
Preprint, Rubtsovsk Industrial Institute, Rubtsovsk, 1998, 32~p.

\bibitem{Nik2025}
Yu.G.~Nikonorov,
{\sl Some extremal geometrical problems},
Siberian Mathematical Journal,  66(5) (2025), 1306--1330, {\bf Zbl.}08129794, {\bf MR}4965346.



\bibitem{NikNik2000}
Yu.G.~Nikonorov, Yu.V.~Nikonorova,
{\sl Generalized Popoviciu's problem},
Tr. Rubtsovsk. Ind. Inst., 7 (2000), 229--232  (in Russian), {\bf Zbl.} 0958.51021.
English translation: arXiv:1806.03345.




\bibitem{Pop1943}
T.~Popoviciu, {\sl Problem 5897},
Gazeta Matematic\u{a}, 49 (1943), p.~322.




\end{thebibliography}
\end{document}